\documentclass[reqno,11pt]{amsart}
\usepackage[utf8]{inputenc}
\usepackage[T1]{fontenc}
\usepackage{lmodern,amssymb,enumitem,microtype,array,bm,mathtools,xparse}
\usepackage[margin=1.15in]{geometry}
\usepackage[hidelinks]{hyperref}
\usepackage[capitalise]{cleveref}
\usepackage{thm-restate}
\newtheorem{theorem}{Theorem}
\newtheorem{lemma}[theorem]{Lemma}

\theoremstyle{definition}
\newtheorem{definition}[theorem]{Definition}
\theoremstyle{remark}

\newtheorem{example}[theorem]{Example}
\newcommand{\leaf}[1]{{\cdot}{#1}}
\newcommand{\unlabelledvertex}[1]{{\cdot}(#1)}
\newcommand{\labelledvertex}[2]{{\cdot}{#1}(#2)}
\NewDocumentCommand{\vertex}{ m g }{\IfNoValueTF{#2}{\unlabelledvertex{#1}}{\labelledvertex{#1}{#2}}}
\newcommand{\Tr}[1]{\mathsf{T}^{#1}}
\newcommand{\leT}{\le_{\mathsf{T}}}
\newcommand{\leA}[1]{\le_{\mathsf{T}}^{#1}}
\newcommand{\rk}{\operatorname{rk}}
\newcommand{\size}[1]{\lvert #1 \rvert}
\providecommand\given{}
\DeclarePairedDelimiterX\Set[1]\{\}{\renewcommand\given{\nonscript\:\delimsize\vert\allowbreak\nonscript\:\mathopen{}}#1}
\newcommand{\OT}{\bm{\Gamma_0}} 
\newcommand{\SVO}{\bm{\vartheta\Omega^\omega}} 

\newcommand{\ws}{\sqsubseteq}
\newcommand{\leS}{\preccurlyeq}
\newcommand{\ST}{\mathsf{ST}} 
\newcommand{\Seq}{\mathrm{Seq}}
\newcommand{\Seqq}[1]{\langle #1 \rangle}
\newcommand{\wsp}{\sqsubseteq^{+}}
\newcommand{\ATR}{\mathsf{ATR}_0}
\newcommand{\ACA}{\mathsf{ACA}_0}
\newcommand{\RCA}{\mathsf{RCA}_0}
\newcommand{\FRA}{\mathrm{FRA}}

\newcommand{\set}[1]{\{#1\}}
\newcommand{\Signs}{\bar{2}}
\newcommand{\ptr}[2]{\vertex{#1}{\leaf{#2}}} 

\title{$\ATR$ does not prove Fraïssé's conjecture}
\date{2026-12-30, v4}

\author{Alakh Dhruv Chopra}
\address{Department of Mathematics: Analysis, Logic
  and Discrete Mathematics \\
  Ghent University \\
  Belgium}
\email{alakhdhruv.chopra@ugent.be}


\begin{document}
\begin{abstract}

We show that $\ATR$ does not prove Fraïssé's conjecture $\FRA$, the statement
that the countable linear orders are well-quasi-ordered under embeddability.
Specifically, we show that $\ATR$ does not prove that well-founded trees (i.e.,
containing no infinite branches) labelled by $\{+,-\}$, called signed trees, are
well-quasi-ordered under homomorphisms, which is equivalent to $\FRA$ by a
theorem of Montalbán \cite{MontalbanJullien}. In fact, the well-quasi-ordering
of signed trees of rank below $\omega^2$ already implies the well-ordering of
the standard ordinal notation system for $\Gamma_0$ (which is unprovable in
$\ATR$), over $\RCA$, using so-called dependent sequences of finite trees as an
intermediate representation. Together with the theorems of Montalbán
\cite{MontalbanJullien,Montalban} and Shore \cite{Shore,FreundManca}, it follows
that Fraïssé's conjecture is strictly stronger than $\ATR$, and that $\ATR$ does
not prove that $\bar{3}$ is $\Delta^0_2$-bqo (where $\bar{3}$ is the antichain
with $3$ elements). Afterwards, we extend the lower bound to the well-ordering
of the small Veblen ordinal $\vartheta\Omega^\omega$, and show that $\FRA$
implies Kruskal's theorem (for unlabelled trees).

\end{abstract}
\maketitle

\section{Introduction}
\label{sec:introduction}


\emph{Fra\"iss\'e's conjecture} $\FRA$ is the statement that the collection of
countable linear orders ordered by \emph{embeddability} (i.e., the existence of
a strictly increasing map) is a well-quasi-order, that is, in every infinite
sequence $(L_i)_{i\in\omega}$ of countable linear orders some $L_i$ embeds into
some $L_j$ with $i<j$. It was proved by Laver \cite{Laver}, leading to the
natural question of its reverse mathematical strength. Montalbán
\cite{Montalban} showed that it is provable in $\Pi^1_1$-$\mathsf{CA}_0$; this
upper bound was later improved by Freund \cite{FreundPartialI} to a weaker
theory of partial impredicativity. For the lower bound, Shore
\cite{Shore,FreundManca} showed that $\FRA$ implies $\ATR$ over $\RCA$. Whether
$\ATR$ and $\FRA$ are equivalent, as conjectured by Clote \cite{Clote} and
others, has been a long-standing open problem \cite[Question~6.29]{Marcone}.

Montalbán in \cite[Definition 2.1]{MontalbanJullien} introduced the notion of
\emph{signed trees} to represent certain countable linear orders. Formally, a
signed tree is a well-founded tree (represented as a set of finite sequences of
natural numbers) in which every vertex is labelled by a sign $+$ or $-$. They
are ordered by tree homomorphisms, which are maps that preserve signs and proper
extensions; we write $T \leS T'$ if there is a homomorphism from $T$ to $T'$.

A signed tree has \emph{rank below $\alpha$} if it has a map into $\alpha$ that
strictly decreases along proper extensions. We write $\ST$ for the class of
signed trees, and $\ST_\alpha$ for the class of those of rank below $\alpha$. It
was shown by Marcone and Montalbán in \cite[Proposition 5.1]{Marcone_2009} that
the well-quasi-ordering of \emph{finite} signed trees is equivalent to the
well-ordering of (a notation system for) $\varphi(2, 0)$ over $\RCA$. We extend
their results to show a lower bound for the well-quasi-ordering of
$\ST_{\omega^2}$.

\begin{restatable}{theorem}{THMreduction}
\label[theorem]{thm:reduction}
  Over $\RCA$, if the signed trees of rank below $\omega^2$
  $(\ST_{\omega^2}, \leS)$ are well-quasi-ordered, then $\OT$ is well-ordered.
\end{restatable}

Here, $\OT$ stands for the standard ordinal notation system for $\Gamma_0$. It
is a classical fact that $\ATR$ does not prove the well-ordering of $\OT$ (see
\cite{Pohlers}, for example).

In \cite[Theorem~4.2]{MontalbanJullien}, Montalbán showed that, over $\RCA$, the
well-quasi-ordering of $\ST$ is equivalent to $\FRA$. In particular, $\FRA$
implies that $\ST_{\omega^2}$ is well-quasi-ordered. Thus we get the following
corollary, and the main result of this paper.

\begin{restatable}{corollary}{CORRfraisse}
\label[corollary]{cor:fra}
  Over $\RCA$, $\FRA$ implies that $\OT$ is well-ordered.
\end{restatable}

\begin{restatable}{theorem}{THMmain}
  \label[theorem]{thm:main}
  $\ATR$ does not prove Fra\"iss\'e's conjecture $\FRA$, nor that the signed
  trees of rank below $\omega^2$ $(\ST_{\omega^2}, \leS)$ are
  well-quasi-ordered.
\end{restatable}

The two theorems are proved in \cref{sec:order-type-results}, followed by a
discussion of their consequences: that $\FRA$ and the statement ``$\bar{3}$ is
$\Delta^0_2$-bqo'' are both strictly stronger than $\ATR$.

The same ideas extend to the small Veblen ordinal $\vartheta\Omega^\omega$,
whose well-ordering is equivalent, over $\ACA$, to Kruskal's theorem
$\mathrm{KT}(\omega)$ for unlabelled trees \cite{RathjenWeiermann}. For brevity,
we condense the results down to a single theorem; the statements are analogous
to the ones above.

\begin{restatable}{theorem}{THMkruskal}
  \label[theorem]{thm:kruskal}
  The following hold:
  \begin{enumerate}
  \item Over $\RCA$, if the signed trees of rank below $\omega^2$
    $(\ST_{\omega^2}, \leS)$ are well-quasi-ordered, then $\SVO$ is well-ordered
    (where $\SVO$ is the ordinal notation system for $\vartheta\Omega^\omega$
    from \cite{RathjenWeiermann}).
  \item Over $\RCA$, $\FRA$ implies that $\SVO$ is well-ordered, and thus $\FRA$
    implies $\mathrm{KT}(\omega)$.
  \item $(\Pi^1_2\text{-}\mathsf{BI})_0$ does not prove Fra\"iss\'e's conjecture
    $\FRA$, nor that the signed trees of rank below $\omega^2$ $(\ST_{\omega^2},
    \leS)$ are well-quasi-ordered.
  \end{enumerate}
\end{restatable}

\subsection*{Proof strategy and organisation}

Our main combinatorial object is the notion of \emph{dependent sequences of
  well-founded trees}, defined in \Cref{sec:trees-and-sequences}. These are
finite sequences of trees with ordinal-ranked vertices, in which the ranks of a
tree are dependent on its index in the sequence. First, we define an
order-reflecting map from dependent sequences to $\ST_{\omega^2}$
(\Cref{sec:signed}). Second, we define an order-reflecting map from the standard
ordinal notation system for $\Gamma_0$ to dependent sequences (\Cref{sec:e}),
and then prove the first set of results -- that $\ATR$ does not prove $\FRA$ --
by a combination of the two maps. As a short extension, in \cref{sec:kruskal},
we also show a similar order-reflecting map from the ordinal notation system for
$\vartheta\Omega^\omega$, and use that to prove the second set of results --
that $\FRA$ implies Kruskal's theorem for unlabelled trees.

\section{Well-founded trees and dependent sequences}
\label{sec:trees-and-sequences}


This section defines well-founded trees, which are trees with linearly ordered
labels (called ranks) on the internal vertices that are strictly increasing away
from the root, and with leaf vertices labelled by elements of a quasi-order.
Here, though, the ranks will just be in $\omega$; a more general treatment will
appear in \cite{WFT}. They are ordered via tree homomorphisms, which are
slightly extended with weakly increasing maps on the ranks. Then, we define
\emph{dependent sequences} of such trees in \Cref{sec:words}, which will serve
as the central combinatorial object connecting ordinal notation systems to
signed trees.

Throughout this section, let \((Q,\le_Q)\) stand for an arbitrary non-empty
quasi-order.

\subsection{Well-founded trees}
\label{sec:wft}


Let $\infty$ denote a symbol strictly greater than every natural number.

\begin{definition}\label[definition]{def:terms}
  The set \(\Tr{\omega}(Q)\) of finite \emph{well-founded trees} and the
  \emph{rank} function \(\rk \colon \Tr{\omega}(Q) \to \omega \cup
  \Set{\infty}\) are defined inductively by:
  \begin{enumerate}
  \item \(\leaf{q} \in \Tr{\omega}(Q)\) for all \(q \in Q\), with
    \(\rk(\leaf{q}) = \infty\);
  \item \(\tau = \vertex{\beta}{\tau_0,\dots,\tau_{k-1}} \in \Tr{\omega}(Q)\)
    for all \(\beta < \omega\), $ 1 \leq k < \omega$, and
    \(\tau_0,\dots,\tau_{k-1} \in \Tr{\omega}(Q)\) such that \(\rk(\tau_i) >
    \beta\) for all \(i<k\), with $\rk(\tau) = \beta$. The trees $\tau_0, \dots,
    \tau_{k-1}$ are referred to as the \emph{children} of $\tau$.
\end{enumerate}
\end{definition}

A tree is identified with its root vertex: \(\leaf{q}\) is a \emph{leaf vertex}
with label \(q\), and \(\vertex{\beta}{\tau_i}_{i<k}\) is an \emph{internal
  vertex} of rank \(\beta\).

Let $\tau \in \Tr{\omega}(Q)$. The \emph{size} of $\tau$, denoted by $|\tau|$,
is $1$ if $\tau$ is a leaf vertex, and $1 + \sum_{i<k} \size{\tau_i}$ if $\tau$
has children $\tau_i$ for $i < k$. The \emph{subtrees of} $\tau$ are $\tau$ and,
if $\tau$ is an internal vertex, the subtrees of the children of $\tau$. The
\emph{leaf vertices of} $\tau$ are the subtrees that are leaf vertices. The
\emph{ranks in} \(\tau\) are the ranks of the subtrees of $\tau$, other than
$\infty$. By definition, if $\sigma$ is a \emph{strict} subtree of $\tau$ (i.e.,
$\sigma \neq \tau$), then $\rk(\sigma) > \rk(\tau)$.

We can order the trees in $\Tr{\omega}(Q)$ using a suitable notion of tree
homomorphisms. However, an equivalent inductive definition is much more useful.

\begin{definition}\label[definition]{def:tree-order}
  For \(\sigma, \tau \in \Tr{\omega}(Q)\) we write \(\sigma \leT \tau\) iff:
  \begin{enumerate}
  \item \(\sigma = \leaf{p}\), \(\tau = \leaf{q}\), and \(p \le_Q q\);
  \item \(\sigma = \leaf{p}\), \(\tau = \vertex{\gamma}{\tau_j}_{j<l}\), and
    \(\sigma \leT \tau_j\) for some \(j<l\);
  \item \(\sigma = \vertex{\beta}{\sigma_i}_{i<k}\), \(\tau =
    \vertex{\gamma}{\tau_j}_{j<l}\), and either:
    \begin{enumerate}
    \item \(\beta < \gamma\) and \(\sigma_i \leT \tau\) for all \(i<k\);
    \item \(\beta = \gamma\) and for all \(i<k\) there is \(j<l\) with
      \(\sigma_i \leT \tau_j\);
    \item \(\beta > \gamma\) and \(\sigma \leT \tau_j\) for some \(j<l\).
    \end{enumerate}
  \end{enumerate}
  In particular, $\sigma \not\leT \tau$ whenever $\sigma$ is an internal vertex
  and $\tau$ is a leaf vertex.
\end{definition}

It is easy to see that the relation $\leT$ is reflexive and transitive; thus
$(\Tr{\omega}(Q), \leT)$ is a quasi-order.

We slightly extend \Cref{def:tree-order} in the presence of weakly increasing
(partial) maps on natural numbers. This will be used heavily in the next
subsection.

\begin{definition}\label[definition]{def:along}
  Let \(\sigma, \tau \in \Tr{\omega}(Q)\), and let $\nu \colon \omega \to
  \omega$ be a weakly increasing partial map defined on the ranks in $\sigma$.
  We write \(\sigma \leA{\nu} \tau\) iff:
  \begin{enumerate}
  \item[(T1)] \(\sigma = \leaf{p}\), \(\tau = \leaf{q}\), and \(p \le_Q q\);
  \item[(T2)] \(\sigma = \leaf{p}\), \(\tau = \vertex{\gamma}{\tau_j}_{j<l}\),
    and \(\sigma \leA\nu \tau_j\) for some \(j<l\);
  \item[(T3)] \(\sigma = \vertex{\beta}{\sigma_i}_{i<k}\), \(\tau =
    \vertex{\gamma}{\tau_j}_{j<l}\), and either:
    \begin{enumerate}
    \item \(\nu(\beta) \leq \gamma\) and \(\sigma_i \leA\nu \tau\) for all \(i<k\);
    \item \(\nu(\beta) > \gamma\) and \(\sigma \leA\nu \tau_j\) for some
      \(j<l\).
    \end{enumerate}
  \end{enumerate}
  Again, $\sigma \not\leA\nu \tau$ whenever $\sigma$ is an internal vertex and
  $\tau$ is a leaf vertex. We abbreviate $\nu$ being defined on the ranks in
  $\sigma$ to just $\nu$ defined on $\sigma$.
\end{definition}

For convenience, the clauses will be referred to by their labels. When $\nu$ is
the identity map, the definition coincides with $\leT$ ((T3a) covers cases (3a)
and (3b) of \Cref{def:tree-order}).

The definition only depends on the values of $\nu$ on the ranks in $\sigma$. The
following properties follow from the inductive definition.

\begin{lemma}\label[lemma]{lem:along}
  Let $\tau_0, \tau_1, \tau_2 \in \Tr{\omega}(Q)$, and let $\kappa, \nu, \mu$ be
  weakly increasing partial maps on $\omega$.
  \begin{enumerate}
  \item Let $\kappa$ be defined and strictly increasing on the ranks in
    $\tau_0$, and let $\kappa(\tau_0)$ be $\tau_0$ with every rank $r$ replaced
    by $\kappa(r)$. Then $\kappa(\tau_0) \in \Tr{\omega}(Q)$, and $\tau_0
    \leA{\kappa} \kappa(\tau_0)$.
  \item Let $\nu$, $\mu$, and the composition $\mu\nu$ be defined on $\tau_0$,
    $\tau_1$, and $\tau_0$, respectively. Let $\kappa$ be defined on $\tau_0$,
    with $\kappa(r) \le \mu\nu(r)$ for every rank $r$ in $\tau_0$. If $\tau_0
    \leA{\nu} \tau_1$ and $\tau_1 \leA{\mu} \tau_2$, then $\tau_0 \leA{\kappa}
    \tau_2$.
\end{enumerate}
\end{lemma}

\begin{proof}
  Part (1) is a simple argument using \cref{def:along}. We show part (2) by
  induction on the trees $\tau_0, \tau_1, \tau_2$. If $\tau_2$ is a leaf vertex,
  then so are $\tau_1$ and $\tau_0$, and it follows from the transitivity of
  $\le_Q$. Assume $\tau_2$ is an internal vertex.

  If $\tau_1$ is a leaf vertex, or if $\mu(\rk(\tau_1)) > \rk(\tau_2)$, then
  $\tau_1 \leA\mu \tau_2'$ for some child $\tau_2'$ of $\tau_2$. By induction
  hypothesis, we get $\tau_0 \leA\kappa \tau_2'$. A short auxiliary induction
  shows that this implies $\tau_0 \leA\kappa \tau_2$.

  Otherwise, $\mu(\rk(\tau_1)) \leq \rk(\tau_2)$ and $\tau_1' \leA\mu \tau_2$
  for all children $\tau_1'$ of $\tau_1$. If $\tau_0$ is a leaf vertex, or if
  $\nu(\rk(\tau_0)) > \rk(\tau_1)$, then $\tau_0 \leA\nu \tau_1'$ for some child
  $\tau_1'$ of $\tau_1$. Since $\tau_1' \leA\mu \tau_2$, we can apply the
  induction hypothesis and get $\tau_0 \leA\kappa \tau_2$ again.

  Finally, let $\nu(\rk(\tau_0)) \leq \rk(\tau_1)$, which implies that
  $\kappa(\rk(\tau_0)) \leq \mu\nu(\rk(\tau_0)) \leq \mu(\rk(\tau_1)) \leq
  \rk(\tau_2)$. By clause (T3a) we get $\tau_0' \leA\nu \tau_1$ for all children
  $\tau_0'$ of $\tau_0$, and by the induction hypothesis it follows that
  $\tau_0' \leA\kappa \tau_2$. Now $\tau_0 \leA\kappa \tau_2$ follows from
  clause (T3a).
\end{proof}

\subsection{Dependent sequences}
\label{sec:words}


Let $\Tr{k}(Q) \subset \Tr{\omega}(Q)$ be the set of trees $\tau$ such that all
ranks in $\tau$ are less than $k$, for $k < \omega$.

\begin{definition}\label[definition]{def:depseq}
  A \emph{dependent sequence} over $\Tr{\omega}(Q)$ is a sequence
  $x=\Seqq{x_0, x_1, \dots, x_{n-1}}$ of length $n \geq 1$ of trees in
  \(\Tr{\omega}(Q)\) such that $x_i \in \Tr{i}(Q)$ for every $i<n$.
\end{definition}

Every rank that occurs in a tree $x_i$ is intended to refer to an earlier index
$j < i$, which motivates the terminology. In particular, $x_0$ is always a leaf
vertex. We write $|x|$ for the length of $x$. If $x_i$ is a leaf vertex, then we
call $i$ a \emph{leaf index} of $x$.

Now we define their ordering. It is similar to weak sequence embeddability, but
we also move the ranks since they are intended to refer to earlier indices in
the sequence.

\begin{definition}\label[definition]{def:ws}
  Let $x$ and $y$ be dependent sequences. We write $x \ws y$ iff there is a
  weakly increasing map $\nu \colon |x| \to |y|$ such that:
  \begin{enumerate}
  \item every leaf index of $y$ has at most one preimage under $\nu$;
  \item for all $i < |x|$, $x_i\leA{\nu} y_{\nu(i)}$.
  \end{enumerate}
  Such a map $\nu$ is said to \emph{witness} $x \ws y$. We write $x \wsp y$ if
  there is \emph{some} map witnessing $x \ws y$ such that $0$ is not in its
  image.
\end{definition}

\begin{lemma}\label[lemma]{lem:qo}
  The relation $\ws$ is a quasi-order on dependent sequences. Moreover, if $x\ws
  y$ and $y\wsp z$, then $x\wsp z$.
\end{lemma}
\begin{proof}
  For reflexivity, we simply take the identity map and reflexivity of $\leT$.
  Let $\nu$ witness $x\ws y$, and let $\mu$ witness $y\ws z$. Then $\mu\nu$
  witnesses $x\ws z$: it is obviously weakly increasing, it satisfies property
  (1) since both $\nu$ and $\mu$ give unique preimages for leaf vertices, and it
  satisfies property (2) by \Cref{lem:along}(2).

  Finally, if $0$ is not in the image of $\mu$, then it is not in the image of
  $\mu\nu$.
\end{proof}

\subsubsection{Unfoldings}

Now we describe a procedure to \emph{unfold} a dependent sequence $x$.
Essentially, the unfolding $x[k]$ removes the first element $x_0$ (necessarily a
leaf vertex), and then replaces every tree of rank 0 by $k$ copies of its
children, along with a suitable update of the ranks of their subtrees so that it
still remains a dependent sequence. Here, we use $+$ for sequence concatenation.

\begin{definition}\label[definition]{def:unfold}
  Let $x$ be a dependent sequence of length $n \geq 2$, and let $k \geq 1$. For
  $1 \leq i < n$, let $Y_i$ be a sequence of trees defined as follows: if $x_i =
  \vertex{0}{\tau_0,\dots,\tau_{l-1}}$ then $Y_i$ consists of $k$ copies of
  $\Seqq{\tau_0,\dots,\tau_{l-1}}$; otherwise $Y_i = \Seqq{x_i}$.

  Consider the sequence of trees $Y_1 + \dots + Y_{n-1}$. For $1 \leq r < n$,
  let $\lambda(r)$ be the index of the last element of $Y_r$ in this sequence
  (equivalently, $|Y_1 + \dots + Y_r| - 1$).

  The \emph{unfolding} $x[k]$ is the sequence of trees $Y_1 + \dots + Y_{n-1}$
  with every rank $r$ that occurs in a subtree replaced by $\lambda(r)$.

  Additionally, let $\pi(j) = i$ if the tree $x[k]_j$ belonged to $Y_i$ (before
  replacing ranks).
\end{definition}

By the definition of the sequences $Y_i$, $0$ is not a rank in any tree in $Y_1 +
\dots + Y_{n-1}$, so replacing the rank using $\lambda$ is well-defined. The map
$\pi$ is weakly increasing from $|x[k]|$ to $\{1,\dots,n-1\}$, the map $\lambda$
is strictly increasing from $\{1,\dots,n-1\}$ to $|x[k]|$, and $\pi\lambda(r) =
r$ for $1 \leq r < n$.

The elements of $x[k]$ are trees by \cref{lem:along}(1), and $x[k]$ is again a
dependent sequence: if $\pi(j)=i$, then the ranks in $x[k]_j$ are of the form
$\lambda(r)$ for $r < i$ (since $x_i \in \Tr{i}(Q)$), and $\lambda(r) < j$ since
$Y_r$ comes before $Y_i$ in $x[k]$.

The next two lemmas are slightly technical, but not too difficult to visualize.

\begin{lemma}\label[lemma]{lem:K1}
  Let $x$ be a dependent sequence of length $n \geq 2$, and $k \ge 1$. Then $\pi$
  witnesses $x[k] \wsp x$.
\end{lemma}
\begin{proof}
  The map $\pi$ is weakly increasing, and $0$ is not in its image. Let $i \ge 1$
  be a leaf index of $x$: by definition $Y_i$ is just $\Seqq{x_i}$, and thus $i$
  has only one preimage under $\pi$.

  Now let $j < |x[k]|$ and $\pi(j) = i$, so that $x[k]_j = \lambda(z)$ where $z$
  is $x_i$ or a child of $x_i$, and $\lambda(z)$ is the tree obtained from $z$
  by replacing every rank $r$ by $\lambda(r)$. As $\pi\lambda(r) = r$ for ranks
  $1 \leq r < n$, we have $\pi(\lambda(z)) = z$. Since $\pi$ is strictly
  increasing on the ranks in $\lambda(z)$, we get $\lambda(z) \leA{\pi} z$ by
  \cref{lem:along}(1). Obviously $z \leT x_i$, so by \cref{lem:along}(2) we get
  $\lambda(z) \leA{\pi} x_i$.
\end{proof}

\begin{lemma}\label[lemma]{lem:K3}
  Let $x$ and $y$ be dependent sequences with $|x| \geq 2$ and $x_0 \leT y_0$.
  If $x[k] \wsp y$ for some $k \geq |y|$, then $x \ws y$.
\end{lemma}
\begin{proof}
  Let $\nu$ witness $x[k] \wsp y$. We define a map $\mu$ that witnesses $x \ws
  y$. Since $x_0 \leT y_0$ (and both are leaf vertices), we set $\mu(0) = 0$.

  Let $i \ge 1$. We use the notation of \cref{def:unfold}. If $x_i$ has rank
  $0$, then $Y_i$ consists of $k \ge |y|$ copies of the children of $x_i$. Since
  $\nu$ has only $|y|-1$ possible values, two consecutive copies must
  necessarily begin at indices (in $x[k]$) that $\nu$ maps to the same index (in
  $y$), say $j$. Then $y_j$ is an internal vertex (since $j$ has at least two
  preimages), and $\nu$ maps every index of the former copy in $Y_i$ to $j$. Set
  $\mu(i) = j$. Otherwise, $Y_i = \Seqq{x_i}$, and $\mu(i) = \nu(\lambda(i))$.

  It is easy to see that $\mu$ is weakly increasing and satisfies property (1).
  We show property (2) for $i < |x|$. For $i = 0$ it is trivial, so let $i \geq
  1$. Note that $\mu(i) \leq \nu(\lambda(i))$ irrespective of the rank of $x_i$.
  By definition, for all $l < |x[k]|$, $x[k]_l \leA\nu y_{\nu(l)}$.

  Let $z$ be $x_i$, or any child of $x_i$ if $x_i$ has rank $0$, and choose $l <
  |x[k]|$ with $x[k]_l = \lambda(z)$ and $\nu(l) = \mu(i)$. Since $z
  \leA{\lambda} x[k]_l$ by \cref{lem:along}(1), $x[k]_l \leA\nu y_{\nu(l)}$, and
  $\mu(r) \le \nu(\lambda(r))$ for the ranks $r$ in $z$, we get $z \leA{\mu}
  y_{\mu(i)}$ by \cref{lem:along}(2).

  If $x_i$ has rank $0$, this holds for every child $z$ of $x_i$. Since
  $y_{\mu(i)}$ is an internal vertex, we get $x_i \leA{\mu} y_{\mu(i)}$ using
  (T3a) and $\mu(0) = 0$.
\end{proof}

\subsubsection{Well-foundedness}

We assign a certain measure to dependent sequences to show that iterated
unfolding eventually terminates. Let $x$ be a dependent sequence, and let $\# x$
be the number of distinct ranks that occur in $x_i$ for $i < |x|$. Assign the
measure $(\# x, |x|)$ to $x$; these pairs, under the lexicographic ordering,
have order type $\omega^2$.

\begin{lemma}\label[lemma]{lem:wf}
  Let $x$ be a dependent sequence with $|x| \ge 2$, and let $k \ge 1$. Then
  $(\#{x[k]},|x[k]|) <_{\text{lex}} (\#{x},|x|)$. Hence there is no infinite
  sequence $x^0,x^1,\dots$ of dependent sequences and numbers $k_i \geq 1$ such
  that $x^{i+1} = x^i[k_i]$ for all $i < \omega$.
\end{lemma}
\begin{proof}
  Recall \cref{def:unfold} and the map $\lambda$. The ranks that occur in the
  trees in $x[k]$ are exactly $\lambda(r)$ for ranks $r > 0$ occurring in $x$.
  If $x$ contains no element of rank $0$, then $\#{x[k]} = \#{x}$ and $|x[k]| =
  |x| - 1$. Otherwise, since $\lambda$ is a strictly increasing map from $\{1,
  \dots, |x|-1\}$ to $|x[k]|$, we get $\#{x[k]} = \#{x} - 1$. In both cases the
  measure decreases along the lexicographic ordering.
\end{proof}

\begin{example}
  Let $x = \Seqq{x_0, x_1, x_2, x_3, x_4}$ be a dependent sequence over
  $\Tr{\omega}(\Signs)$ (where $\Signs$ is the antichain with $2$ elements) with
  \begin{gather*}
    x_0=\leaf{+}, \qquad x_1=\vertex{0}{\leaf{-}}, \qquad
    x_2=\vertex{0}{\vertex{1}{\leaf{+}}, \leaf{-}}, \qquad x_3=\leaf{+}, \\
    x_4=\vertex{1}{\vertex{2}{\vertex{3}{\leaf{+}}, \leaf{-}},\,
      \vertex{2}{\vertex{3}{\leaf{-}}, \leaf{+}}},
  \end{gather*}
  so the ranks $0, \dots, 3$ refer to the indices of $x_0, \dots, x_3$. The
  unfolding $x[3]$ is:
  \begin{align*}
    x[3] = \Seqq{ & \leaf{-}, \leaf{-}, \leaf{-}, \vertex{2}{\leaf{+}},
                    \leaf{-}, \vertex{2}{\leaf{+}}, \leaf{-}, \vertex{2}{\leaf{+}},
                    \leaf{-}, \leaf{+}, \\
                  & \vertex{2}{\vertex{8}{\vertex{9}{\leaf{+}}, \leaf{-}},
                    \vertex{8}{\vertex{9}{\leaf{-}}, \leaf{+}}}}.
  \end{align*}
  Here, $\lambda(1) = 2$, $\lambda(2) = 8$, and $\lambda(3) = 9$, so the ranks
  $1, 2, 3$ became $2, 8, 9$. Conversely, $\pi(0) = \pi(1) = \pi(2) = 1$,
  $\pi(3) = \dots = \pi(8) = 2$, $\pi(9) = 3$, and $\pi(10) = 4$, and $\pi$
  witnesses $x[3] \wsp x$ (by \cref{lem:K1}).

  The sequence $x[3]$ is longer than $x$, but it has one fewer rank:
  $(\#x,|x|)=(4,5)$ and $(\#{x[3]},|x[3]|)=(3,11)$. Since no element of $x[3]$
  has rank $0$, for every $k \geq 1$ we get $x[3][k]$ as:
  \begin{align*}
    x[3][k] = \Seqq{ & \leaf{-}, \leaf{-}, \vertex{1}{\leaf{+}},
                       \leaf{-}, \vertex{1}{\leaf{+}}, \leaf{-}, \vertex{1}{\leaf{+}},
                       \leaf{-}, \leaf{+}, \\
                     & \vertex{1}{\vertex{7}{\vertex{8}{\leaf{+}}, \leaf{-}},
                       \vertex{7}{\vertex{8}{\leaf{-}}, \leaf{+}}}},
  \end{align*}
  with measure $(3,10)$.
\end{example}

\section{Signed trees}
\label{sec:signed-trees}


This section defines Montalbán's signed trees, well-founded trees with vertices
labelled by $\Signs$ (or $\{+,-\}$) and ordered using tree homomorphisms. We
then give an order-reflecting map $S$ from dependent sequences of trees in
$\Tr{\omega}(\Signs)$ to $\ST_{\omega^2}$.

\subsection{Signed trees}
\label{sec:signed-def}


Let $\Seq$ stand for the set of finite sequences of positive natural numbers
(i.e., greater than 0). For $\sigma, \tau \in \Seq$, we write $\sigma \subset
\tau$ if $\sigma$ is a proper initial segment of $\tau$.

A subtree of $\Seq$ is a subset that is closed under initial segments. It is
well-founded if it contains no infinite increasing sequence $\sigma_0 \subset
\sigma_1 \subset \dots$. Note that the two terms are used differently in
\cref{sec:wft}. Now we recall Montalbán's definition
\cite[Definition~2.1]{MontalbanJullien}.

\begin{definition}\label[definition]{def:signed}
  A \emph{signed tree} is a pair \(\langle T, s_T\rangle\), where \(T\) is a
  well-founded subtree of \(\Seq\) and \(s_T\) is a map from \(T\) to $\Signs$,
  called a \emph{sign function}. We usually write \(T\) instead of \(\langle T,
  s_T\rangle\). A \emph{homomorphism} from a signed tree \(T\) to a signed tree
  \(T'\) is a map \(f\colon T\to T'\) such that:
  \begin{enumerate}
  \item \(f(\sigma)\subset f(\tau)\) for all \(\sigma\subset\tau\) in \(T\), and
  \item \(s_{T'}(f(\sigma)) = s_T(\sigma)\) for all \(\sigma\in T\).
  \end{enumerate}
  We write \(T \leS T'\) if there is a homomorphism from \(T\) to \(T'\). We
  denote the class of all signed trees, as well as the quasi-order $(\ST,
  \leS)$, by $\ST$.
\end{definition}

We will identify $\bar{2}$ with the set $\{+,-\}$, as in the original
definition, and refer to the leaf vertices $\leaf{+}$ and $\leaf{-}$ as
\emph{signs}. Technically, \cite[Definition~2.1]{MontalbanJullien} defines
signed trees using sequences of natural numbers (including $0$), but this
distinction is completely harmless; it only makes concepts in the next
subsection easier to state.

\begin{definition}\label[definition]{def:rank}
  A signed tree \(T\) has \emph{rank below $\alpha$} for an ordinal $\alpha$ if
  there is a map \(\rho\colon T\to\alpha\) such that $\sigma \subset \tau$
  implies $\rho(\tau) < \rho(\sigma)$ for all $\sigma, \tau \in T$. We write
  $\ST_\alpha$ for the class of signed trees of rank below $\alpha$, and for the
  quasi-order $(\ST_\alpha, \leS)$.
\end{definition}

In the following subsection, we will end up only needing $\ST_{\omega^2}$.

\subsection{From dependent sequences to signed trees}
\label{sec:signed}


For a dependent sequence $x$ and a finite sequence $\sigma =
\Seqq{k_0,\dots,k_{l-1}} \in \Seq$ (so that $k_i \geq 1$ for all $i < l$), let
$x[\sigma]$ denote $x[k_0][k_1]\dots[k_{l-1}]$ \emph{if} it is defined: that is,
$|x[\sigma']| \geq 2$ for all $\sigma' \subset \sigma$. For the empty sequence
$\sigma = \Seqq{}$, $x[\sigma] = x$.

\begin{definition}\label[definition]{def:S}
  Let $x$ be a dependent sequence over $\Tr{\omega}(\Signs)$. The signed tree
  $S(x)$ is defined as
  $$ S(x) = \Set{ \sigma \in \Seq \given x[\sigma]
    \text{ is defined} }, $$
  and $s_{S(x)}(\sigma)$ is equal to the label of the leaf vertex $x[\sigma]_0$.
  The set $S(x)$ is clearly closed under initial segments, and is well-founded
  by \cref{thm:trees}(1) shown later.
\end{definition}

Now we show that the map $S$ is actually an order-reflecting map.

First a quick lemma, which follows from repeated applications of \cref{lem:qo}
and \cref{lem:K1}.

\begin{lemma}\label[lemma]{lem:unfolding-seq}
  For a dependent sequence $x$ and non-empty $\sigma \in \Seq$, if $x[\sigma]$
  is defined then $x[\sigma] \wsp x$.
\end{lemma}

Recall that a map $f$ from a quasi-order $(P,\le_P)$ to another quasi-order
$(Q,\le_Q)$ is order-reflecting if $f(p) \le_Q f(q)$ implies $p \le_P q$ for all
$p,q \in P$.

\begin{theorem}\label[theorem]{thm:trees}
  For all dependent sequences $x$ and $y$ over $\Tr{\omega}(\Signs)$:
  \begin{enumerate}
  \item $S(x) \in \ST_{\omega^2}$.
  \item $S(x) \leS S(y)$ implies $x\ws y$.
  \end{enumerate}
  Thus, $S$ is an order-reflecting map from dependent sequences over
  $\Tr{\omega}(\Signs)$ ordered by $\ws$ to $(\ST_{\omega^2}, \leS)$.
\end{theorem}

\begin{proof}
  We use the notation from \cref{lem:wf}. For $\sigma\in S(x)$ let $\rho(\sigma)
  = \omega \cdot \#x[\sigma] + |x[\sigma]|$. The range of $\rho$ is contained in
  $\omega^2$, and $\sigma' \subset \sigma$ implies $\rho(\sigma) <
  \rho(\sigma')$ by \cref{lem:wf}. Thus, the well-ordering of $\omega^2$ implies
  that $S(x)$ is well-founded, and has rank below $\omega^2$. This proves (1).

  Let $g$ be a homomorphism from $S(x)$ to $S(y)$. First we show that
  $x[\sigma]\ws y[g(\sigma)]$ for every $\sigma\in S(x)$ by induction on
  $\rho(\sigma)$.

  Let $a = x[\sigma]$ and $b = y[g(\sigma)]$. As $g$ preserves signs, $a_0 =
  b_0$, so if $|a| = 1$ then $a \ws b$. Let $|a|\ge2$, and let $|b| = k > 0$.
  Then $\sigma + \Seqq{k} \in S(x)$, and $g(\sigma + \Seqq{k}) = g(\sigma) +
  \tau$ for some non-empty $\tau$.

  Consider $a[k] = x[\sigma][k] = x[\sigma + \Seqq{k}]$. Since $\rho(\sigma +
  \Seqq{k}) < \rho(\sigma)$, we can apply the induction hypothesis and get $a[k]
  \ws b[\tau] = y[g(\sigma)][\tau] = y[g(\sigma + \Seqq{k})]$. By
  \cref{lem:unfolding-seq}, $b[\tau] \wsp b$, and thus by \cref{lem:qo} we get
  $a[k] \wsp b$. Finally, by \cref{lem:K3} we get $a \ws b$.

  When $\sigma = \Seqq{}$, this gives $x[\Seqq{}] = x \ws y[g(\Seqq{})]$. By
  \cref{lem:unfolding-seq} (or reflexivity if $g(\Seqq{}) = \Seqq{}$) we get
  $y[g(\Seqq{})] \ws y$, and finally $x \ws y$.
\end{proof}

\section{Fraïssé's conjecture and $\ATR$}
\label{sec:order-type}


This section first states the standard ordinal notation system $\OT$ with order
type $\Gamma_0$. We then define a map $e$ from $\OT$ to dependent sequences of
trees in $\Tr{\omega}(\Signs)$ such that $e$ is also an order-reflecting map.
Finally, we combine the maps $e$ and $S$ (from \cref{sec:signed}) to show that
$\ATR$ does not prove $\FRA$.

\subsection{The ordinal notation system for $\Gamma_0$}
\label{sec:ot}


We state the standard ordinal notation system for $\Gamma_0$, whose terms are
built using $0$, addition $+$, and the binary Veblen function $\varphi$. This
essentially follows \cite[Definition~4.5]{FreundRathjen} (with an empty linear
order).

\begin{definition}\label[definition]{def:ot}
  The set of terms $\OT$, along with the relation $\prec$ of
  \cref{def:ot-order}, is defined simultaneously by induction:
  \begin{enumerate}
  \item $0 \in \OT$;
  \item \emph{principal} terms $\varphi(s, t) \in \OT$ for all $s, t \in \OT$
    such that $t$ is not a principal term $\varphi(t_0, t_1)$ with $s \prec
    t_0$;
  \item \emph{sums} $t_0 + \dots + t_{n-1} \in \OT$ for all $n \geq 2$ and all
    principal terms $t_0, \dots, t_{n-1} \in \OT$ such that $t_{i+1} \preceq
    t_i$ for all $i < n-1$.
  \end{enumerate}
\end{definition}

Let $t \in \OT$. The \emph{size} of $t$, denoted by $\size{t}$, is the number of
symbols $0$, $\varphi$, and $+$ used in its representation. The \emph{summands}
of $t$ are: none if $t = 0$, $t$ itself if it is principal, and $t_0, \dots,
t_{n-1}$ if $t = t_0 + \dots + t_{n-1}$.

\begin{definition}\label[definition]{def:ot-order}
  For $s, t \in \OT$ we write $s \prec t$ iff:
  \begin{enumerate}
  \item[(N1)] $s = \varphi(s_0, s_1)$, $t = \varphi(t_0, t_1)$, and either:
    \begin{enumerate}
    \item $s_0 \prec t_0$ and $s_1 \prec t$;
    \item $s_0 = t_0$ and $s_1 \prec t_1$;
    \item $s_0 \succ t_0$ and $s \prec t_1$.
    \end{enumerate}
  \item[(N2)] $s$ and $t$ are not both principal terms, and the list of summands
    of $s$ is lexicographically smaller than the list of summands of $t$ (where
    a proper initial segment is smaller).
  \end{enumerate}
  In particular, $0 \prec t$ whenever $t \neq 0$. We write $s \preceq t$ if $s
  \prec t$ or $s = t$, and $s \succ t$ if $t \prec s$. For convenience, we will
  later refer to the two clauses by their labels.
\end{definition}

Note that \cref{def:ot,def:ot-order} are by simultaneous induction on the sizes
of the terms. The \emph{ordinal notation system} $\OT$ refers to the terms $\OT$
and their ordering $\prec$. We will also need the following fact from
\cite[Lemma~4.6(b)]{FreundRathjen}.

\begin{lemma}\label[lemma]{lem:lo}
  For all $s, t, u \in \OT$:
  \begin{enumerate}
  \item Exactly one of $s \prec t$, $s = t$, and $t \prec s$ holds.
  \item If $s \prec t$ and $t \prec u$, then $s \prec u$.
  \end{enumerate}
  Thus, $(\OT, \preceq)$ is a linear order, with least element $0$.
\end{lemma}

\subsection{A lower bound for dependent sequences}
\label{sec:e}


Now we define an order-reflecting map $e$ from $\OT$ to dependent sequences over
$\Tr{\omega}(\Signs)$. Essentially, $e(t)$ lists the terms from which $t$ is
built in increasing order, and uses ranks to refer to their \emph{arguments}.

We can consider every non-zero $t \in \OT$ to be built from a binary operation,
either $\varphi$ or $+$, with arguments $t^0$ and $t^1$. Specifically, for a
principal term $t = \varphi(t_0, t_1)$ its arguments are $t^0 = t_0$ and $t^1 =
t_1$; and for a sum $t = t_0 + t_1 + \dots + t_{n-1}$, the arguments are $t^0 =
t_0$ and $t^1 = t_1 + \dots + t_{n-1}$.

\begin{lemma}\label[lemma]{lem:arguments}
  Let $s, t \in \OT$ be non-zero.
  \begin{enumerate}
  \item We have $s^0 \prec s$ and $s^1 \prec s$ for the arguments $s^0, s^1$ of
    $s$.
  \item Assume $s$ is a sum or $t$ is a principal term. If $s^0 \preceq t^0$ and
    $s^1 \preceq t^1$, then $s \preceq t$.
  \end{enumerate}
\end{lemma}
\begin{proof}
  Part (1) follows from \cite[Lemma~4.6(a)]{FreundRathjen} and the fact that the
  summands of a sum are non-increasing.

  We show part (2): that $s \preceq t$. If $s = t$ it is trivial, so assume
  otherwise. If $s$ and $t$ are both sums, it follows readily from (N2).

  Let $t$ be a principal term. If $s$ is also a principal term, then if $s^0 =
  t^0$ it follows from (N1b), otherwise $s^1 \preceq t^1 \prec t$ (by part (1))
  and it follows from (N1a). If $s$ is a sum, then $s^0 \preceq t^0 \prec t$
  (again by part (1)), and it follows from (N2).
\end{proof}

(\cref{lem:arguments}(2) does not hold for a principal term $s$ and a sum $t$:
for example, for $s = \varphi(1, 0)$ and $t = 1 + 1$, where $1 = \varphi(0,0)$.)

Now, for a term $t \in \OT$, we define a set $D(t)$ closed under arguments. We
use that to define the promised map $e$ to dependent sequences over
$\Tr{\omega}(\Signs)$.

\begin{definition}\label[definition]{def:D}
  For $t \in \OT$, let $D(t)$ be the smallest set such that:
  \begin{enumerate}
  \item $0 \in D(t)$, $t \in D(t)$;
  \item if $s \in D(t)$ is non-zero then the arguments $s^0, s^1 \in D(t)$.
  \end{enumerate}
  Since arguments have smaller size, $D(t)$ is finite, and by
  \cref{lem:arguments}(1), $t$ is its largest element.
\end{definition}

\begin{definition}\label[definition]{def:e}
  Let $t \in \OT$. Set $\delta_0 = \delta_1 = 0$, and let $\delta_2 \prec
  \delta_3 \prec \dots \prec \delta_{n-1}$ be all the elements of $D(t)$ listed
  in increasing order, so that $\delta_2 = 0$ and $\delta_{n-1} = t$. We define
  the sequence $e(t) = \Seqq{x_0, x_1, \dots, x_{n-1}}$ as follows: if $\delta_i
  = 0$ then $x_i = \leaf{+}$; otherwise
  $$
  x_i = \vertex{r}{\ptr{a}{+}, \ptr{b}{-}},
  $$
  where $a, b \geq 2$ are the indices with $\delta_a = \delta_i^0$ and $\delta_b
  = \delta_i^1$ (the arguments of $\delta_i$), and $r = 0$ if $\delta_i$ is a
  sum and $r = 1$ if $\delta_i$ is principal (this is why we need the initial
  shift by 2).
\end{definition}

By \cref{lem:arguments}(1), we have $a, b < i$, and obviously $r < a, b$. Thus,
$e(t)$ is indeed a dependent sequence, with leaf indices $0$, $1$, and $2$. Note
that we use the signs to distinguish the two arguments, and the ranks $0$ and
$1$ to distinguish sums from principal terms.

\begin{example}
  Let $t = \varphi(1, \omega+1) + \omega + 1$, where $1 = \varphi(0, 0)$ and
  $\omega = \varphi(0, 1)$. The arguments of $t$ are $t^0 = \varphi(1,
  \omega+1)$ and $t^1 = \omega+1$, and $D(t)$ consists of $0 \prec 1 \prec
  \omega \prec \omega+1 \prec \varphi(1, \omega+1) \prec t$. Thus, $e(t) =
  \Seqq{x_0,\dots,x_7}$ has $x_0 = x_1 = x_2 = \leaf{+}$ and:
  \begin{gather*}
    x_3 = \vertex{1}{\ptr{2}{+}, \ptr{2}{-}}, \qquad
    x_4 = \vertex{1}{\ptr{2}{+}, \ptr{3}{-}}, \qquad
    x_5 = \vertex{0}{\ptr{4}{+}, \ptr{3}{-}}, \\
    x_6 = \vertex{1}{\ptr{3}{+}, \ptr{5}{-}}, \qquad
    x_7 = \vertex{0}{\ptr{6}{+}, \ptr{5}{-}}.
  \end{gather*}
  Here, $x_3, \dots, x_7$ correspond to $1$, $\omega$, $\omega+1$, $\varphi(1,
  \omega+1)$, and $t$ respectively. For instance, $x_7$ has rank $0$ since $t$
  is a sum, and the ranks $6$ and $5$ in it refer to the indices of $x_6$ and
  $x_5$. Note that $\omega+1$ occurs twice in $t$ but only once in $D(t)$, so
  the rank $5$ in both $x_6$ and $x_7$ refers to $x_5$.
\end{example}

Now we see how $\leA{\nu}$ behaves on the elements of $e(t)$ that are not leaf
vertices.

\begin{lemma}\label[lemma]{lem:elements}
  Let $\sigma = \vertex{r}{\ptr{a}{+}, \ptr{b}{-}}$ and $\tau =
  \vertex{r'}{\ptr{c}{+}, \ptr{d}{-}}$ be trees in $\Tr{\omega}(\Signs)$, and
  let $\nu$ be a weakly increasing partial map defined on $\sigma$. If $\sigma
  \leA{\nu} \tau$, then $\nu(r) \leq r'$, $\nu(a) \leq c$, and $\nu(b) \leq d$.
\end{lemma}
\begin{proof}
  Since $\Signs$ is an antichain and both signs label leaf vertices in $\sigma$,
  we get $\sigma \not\leA{\nu} \ptr{c}{+}$ and $\sigma \not\leA{\nu}
  \ptr{d}{-}$. Thus $\sigma \leA\nu \tau$ must hold by (T3a), with $\nu(r) \leq
  r'$, $\ptr{a}{+} \leA{\nu} \tau$, and $\ptr{b}{-} \leA{\nu} \tau$.

  If $\ptr{a}{+} \leA{\nu} \tau$ holds by (T3a), then $\nu(a) \leq r' < c$.
  Otherwise, it holds by (T3b), with $\ptr{a}{+} \leA{\nu} \ptr{c}{+}$. This
  holds by (T3a) since $\ptr{a}{+} \not\leA{\nu} \leaf{+}$, and so we get
  $\nu(a) \leq c$. Similarly, $\nu(b) \leq d$.
\end{proof}

Finally, we show the fact that $e$ is an order-reflecting map.

\begin{theorem}\label[theorem]{thm:e}
  For all $s, t \in \OT$, $e(s) \ws e(t)$ implies $s \preceq t$. Thus, $e$ is an
  order-reflecting map from $\OT$ ordered by $\preceq$ to dependent sequences
  over $\Tr{\omega}(\Signs)$ ordered by $\ws$.
\end{theorem}

\begin{proof}
  Let $x = e(s)$ and $y = e(t)$, and let $(\delta^s_i)_{i < |x|}$ and
  $(\delta^t_j)_{j<|y|}$ be the terms from \cref{def:e} for $s$ and $t$
  respectively. Let $\nu$ witness $x \ws y$. First we show that $\delta^s_i
  \preceq \delta^t_{\nu(i)}$ for every $i < |x|$ by induction on $i$.

  When $i \leq 2$, $\delta^s_i = 0$ and the statement is trivial. Let $i > 2$.
  Then $x_i$ is an internal vertex, and since $x_i \leA{\nu} y_{\nu(i)}$, so is
  $y_{\nu(i)}$. Let $x_i = \vertex{r}{\ptr{a}{+}, \ptr{b}{-}}$ and $y_{\nu(i)} =
  \vertex{r'}{\ptr{c}{+}, \ptr{d}{-}}$. By \cref{lem:elements}, we get $\nu(r)
  \leq r'$, $\nu(a) \leq c$, and $\nu(b) \leq d$.

  Since $a < i$, we can apply the induction hypothesis and get $\delta^s_a
  \preceq \delta^t_{\nu(a)}$, and $\delta^t_{\nu(a)} \preceq \delta^t_c$ since
  $\nu(a) \leq c$. Thus, $\delta^s_a \preceq \delta^t_c$, and similarly
  $\delta^s_b \preceq \delta^t_d$.

  If $\delta^s_i$ is a principal term and $\delta^t_{\nu(i)}$ is a sum, then $r
  = 1$ and $r' = 0$, so $\nu(0) = \nu(1) = 0$. This is not possible since $0$ is
  a leaf index of $y$, and can have at most one preimage by definition. Thus,
  $\delta^s_i$ is a sum or $\delta^t_{\nu(i)}$ is a principal term, and we get
  $\delta^s_i \preceq \delta^t_{\nu(i)}$ by \cref{lem:arguments}(2).

  When $i = |x| - 1$, this gives us $s \preceq \delta^t_{\nu(i)} \preceq t$.
\end{proof}

\subsection{Results}
\label{sec:order-type-results}

We now piece together the two parts and prove the first set of results stated in
\cref{sec:introduction}. We restate the statements for convenience.

Recall that, given an order-reflecting map from a quasi-order $P$ to another
quasi-order $Q$, if $Q$ is a well-quasi-order then $P$ is also a
well-quasi-order. This holds over $\RCA$. A linear well-quasi-order is, of
course, a well-order (up to equivalence classes).

\THMreduction*

\begin{proof}
  Recall the maps $S$ from \cref{def:S}, and $e$ from \cref{def:e}. By
  \cref{thm:trees} and \cref{thm:e}, their composition $S \circ e$ is an
  order-reflecting map from $\OT$ to $\ST_{\omega^2}$. Thus, if $\ST_{\omega^2}$
  is well-quasi-ordered, then so is $\OT$. By \cref{lem:lo} it is a linear
  order, and thus a well-order.

  This argument can be carried out in $\RCA$. Both
  \cref{sec:trees-and-sequences} and \cref{sec:signed-trees} involve finite
  objects and maps between them, and the signed trees $S(x)$ which are
  computable uniformly in $x$. The only well-ordering used is that of
  $\omega^2$, which $\RCA$ suffices to prove. For \cref{sec:ot,sec:e}, the
  ordinal notation system $(\OT, \prec)$ and its properties -- including
  linearity -- are formalizable in $\RCA$; this is noted in
  \cite{FreundRathjen}. For a term $t \in \OT$, the set $D(t)$ is finite and
  $e(t)$ is easily computable as well.
\end{proof}

By \cite[Theorem~4.2]{MontalbanJullien} of Montalbán -- that over $\RCA$, $\FRA$
is equivalent to the well-quasi-ordering of $\ST$ -- we get the immediate
corollary.

\CORRfraisse*

Since $\ATR$ cannot prove that $\OT$ is a well-order -- it is a classical fact
that $\Gamma_0$ is the proof-theoretic ordinal of $\ATR$, see \cite{Pohlers} --
we get our main result.

\THMmain*

We note two further consequences.

\begin{enumerate}

\item By Shore's theorem \cite{Shore} (with a gap in its proof filled by Freund
  and Manca \cite{FreundManca}), $\FRA$ implies $\ATR$ over $\RCA$. Along with
  \cref{thm:main}, we get that $\FRA$ is strictly stronger than $\ATR$.

\item Montalbán \cite{Montalban} showed that the statement ``$\bar{3}$ is
  $\Delta^0_2$-bqo'' (where $\bar{3}$ is the antichain with 3 elements) implies
  $\FRA$ over $\ATR$. Moreover, Freund \cite{FreundThree} showed that
  ``$\bar{3}$ is $\Delta^0_2$-bqo'' implies $\ATR$ over $\RCA$. Again by
  \cref{thm:main}, this statement is also strictly stronger than $\ATR$.

\end{enumerate}

These are negative answers to both parts of Question~6.29 in Marcone's survey
\cite{Marcone}, which asked whether $\FRA$ is equivalent to $\ATR$, and whether
$\ATR$ proves that $\bar{3}$ is $\Delta^0_2$-bqo.

\section{Fraïssé's conjecture and Kruskal's theorem}
\label{sec:kruskal}


We now strengthen the lower bound of \cref{cor:fra}, and show that $\FRA$
implies Kruskal's theorem $\mathrm{KT}(\omega)$ (over $\RCA$). Recall that
$\mathrm{KT}(\omega)$ is the statement that finite trees are well-quasi-ordered
by embeddability that preserves infima (here, the parameter $\omega$ denotes
that vertices may have an unbounded, but finite, number of children). The
contents of this section are purposefully quite similar to
\cref{sec:order-type}.

First, we state the ordinal notation system $\SVO$ that Rathjen and Weiermann
\cite{RathjenWeiermann} use to determine the strength of Kruskal's theorem.
Then, as before, we define a map $e_\vartheta$ from $\SVO$ to dependent sequences of
trees in $\Tr{\omega}(\Signs)$ such that $e_\vartheta$ is also an order-reflecting map.

\subsection{The ordinal notation system for $\vartheta\Omega^\omega$}
\label{sec:kt}

We state the ordinal notation system of Rathjen and Weiermann for the small
Veblen ordinal $\vartheta\Omega^\omega$, whose terms are built using the
constants $0$ and $\Omega$, the function $\vartheta$, and sums of powers of
$\omega$. This essentially follows \cite[Definition~1.1]{RathjenWeiermann} for
the set of terms, and \cite[Lemma~1.2(7)]{RathjenWeiermann} for the ordering.

\begin{definition}\label[definition]{def:ta}
  The set of terms $\mathrm{OT}(\vartheta)$, along with the relation $\prec$ of
  \cref{def:ta-order}, is defined simultaneously by induction:
  \begin{enumerate}
  \item $0 \in \mathrm{OT}(\vartheta)$;
  \item the \emph{$\varepsilon$-terms} $\Omega \in \mathrm{OT}(\vartheta)$, and
    $\vartheta\xi \in \mathrm{OT}(\vartheta)$ for all $\xi \in
    \mathrm{OT}(\vartheta)$;
  \item the \emph{$\omega$-sums} $\omega^{\beta_0} + \dots +
    \omega^{\beta_{k-1}} \in \mathrm{OT}(\vartheta)$ for all $k \geq 1$ and all
    $\beta_0, \dots, \beta_{k-1} \in \mathrm{OT}(\vartheta)$ such that
    $\beta_{i+1} \preceq \beta_i$ for all $i < k-1$, and $\beta_0$ is not an
    $\varepsilon$-term if $k = 1$. Here, $\omega^t$ denotes $t$ itself if $t$ is
    an $\varepsilon$-term.
  \end{enumerate}
\end{definition}

Let $t \in \mathrm{OT}(\vartheta)$. The \emph{size} of $t$, denoted by
$\size{t}$, is the number of symbols $0$, $\Omega$, $\omega$, and $\vartheta$
used in its representation. The \emph{exponents} of $t$ are: none if $t = 0$,
$t$ itself if it is an $\varepsilon$-term, and $\beta_0, \dots, \beta_{k-1}$ if
$t = \omega^{\beta_0} + \dots + \omega^{\beta_{k-1}}$. We define $t^*$ by $0^* =
\Omega^* = 0$, $(\vartheta\xi)^* = \vartheta\xi$, and $(\omega^{\beta_0} + \dots +
\omega^{\beta_{k-1}})^* = \max\set{\beta_0^*, \dots, \beta_{k-1}^*}$, intended to
denote the largest term $\vartheta\xi$ used in the representation of $t$ (and $0$
if there is none).

\begin{definition}\label[definition]{def:ta-order}
  For $s, t \in \mathrm{OT}(\vartheta)$ we write $s \prec t$ iff:
  \begin{enumerate}
  \item[(K1)] $s = \vartheta\xi$, $t = \vartheta\eta$, and either:
    \begin{enumerate}
    \item $\xi \prec \eta$ and $\xi^* \prec t$;
    \item $\eta \prec \xi$ and $s \preceq \eta^*$.
    \end{enumerate}
  \item[(K2)] $s = \vartheta\xi$ and $t = \Omega$.
  \item[(K3)] at least one of $s$ and $t$ is $0$ or an $\omega$-sum, and the
    list of exponents of $s$ is lexicographically smaller than the list of
    exponents of $t$ (where a proper initial segment is smaller).
  \end{enumerate}
  In particular, $0 \prec t$ whenever $t \neq 0$. We write $s \preceq t$ if $s
  \prec t$ or $s = t$. For convenience, we will later refer to the three clauses
  by their labels.
\end{definition}

Note that \cref{def:ta,def:ta-order} are by simultaneous induction on the sizes
of the terms.

The ordinal notation system $\SVO$ refers to the terms $t \in
\mathrm{OT}(\vartheta)$ with $t \prec \vartheta(\Omega^\omega)$, ordered by
$\prec$. Formally, $t \prec \vartheta(\Omega^\omega)$ means that $t \prec
\vartheta(\Omega^n)$ for some $n \geq 1$, where $\Omega^n$ is the term
$\omega^{\Omega + \dots + \Omega}$ ($n$ copies of $\Omega$). We will also need
the following facts, which follow from \cite[Lemmas~1.2--1.3]{RathjenWeiermann}
and \cite[Proposition~1.1]{RathjenWeiermann}, respectively.

\begin{lemma}\label[lemma]{lem:vartheta}
  The following hold for $(\SVO, \prec)$.
  \begin{enumerate}
  \item $(\SVO, \preceq)$ is a linear order, with least element $0$.
  \item For every term $\vartheta\xi \in \SVO$ we have $\vartheta\xi =
    \vartheta(\Omega^{k-1} \cdot \alpha_{k-1} + \dots + \Omega^0 \cdot
    \alpha_0)$ for unique $k \geq 1$ and terms $\alpha_0, \dots, \alpha_{k-1}
    \prec \vartheta\xi$ with $\alpha_{k-1} \neq 0$ if $k > 1$.
  \end{enumerate}
\end{lemma}

In (2), $\Omega^i \cdot \alpha_i$ is the sum of the terms $\omega^{\Omega \cdot
  i + \beta}$ for the exponents $\beta$ of $\alpha_i$, with $\Omega \cdot i$
being the sum of $i$ copies of $\Omega$.

\subsection{A stronger lower bound for dependent sequences}
\label{sec:e-kt}

Now we define a map $e_\vartheta$ from $\SVO$ to dependent sequences over
$\Tr{\omega}(\Signs)$, and show that it is order-reflecting. As in \cref{sec:e},
$e_\vartheta(t)$ lists the terms from which $t$ is built in increasing order,
and uses ranks to refer to their \emph{arguments}.

\begin{definition}\label[definition]{def:kt-arguments}
  Let $t \in \SVO$ with $t \neq 0$. The \emph{arguments} of $t$ are defined as
  follows:
  \begin{enumerate}
  \item If $t$ is an $\varepsilon$-term such that $t = \vartheta\xi =
    \vartheta(\Omega^{k-1} \cdot \alpha_{k-1} + \dots + \Omega^0 \cdot
    \alpha_0)$ (as in \cref{lem:vartheta}(2)), its arguments are a sequence
    $(t^{i,0}, t^{i,1})_{i<k}$ with $t^{i,0} = i$ and $t^{i,1} = \alpha_{k-1}
    \oplus \dots \oplus \alpha_i$ for $i < k$.
  \item If $t$ is an $\omega$-sum $\omega^{\beta_0} + \dots +
    \omega^{\beta_{k-1}}$, its arguments are $t^{0,0} = \beta_0$ and $t^{0,1} =
    \omega^{\beta_1} + \dots + \omega^{\beta_{k-1}}$ (or $0$ if $k = 1$).
  \end{enumerate}
  In (1), we identify a number $i$ with the sum of $i$ copies of $\omega^0$, and
  write $s \oplus s'$ for the term whose exponents are those of $s$ and $s'$ in
  weakly decreasing order.
\end{definition}

Now we state the analogue of \cref{lem:arguments}.

\begin{lemma}\label[lemma]{lem:kt-arguments}
  Let $s, t \in \SVO$ with $s,t \neq 0$. Let the arguments of $s$ and $t$ be
  $(s^{i,0}, s^{i,1})_{i<k}$ and $(t^{j,0}, t^{j,1})_{j<l}$ respectively.
  \begin{enumerate}
  \item We have $s^{i,0} \prec s$ and $s^{i,1} \prec s$ for all $i < k$.
  \item Assume $s$ is an $\omega$-sum or $t$ is an $\varepsilon$-term.
    If for every $i < k$ there is some $j < l$ such that $s^{i,0} \preceq
    t^{j,0}$ and $s^{i,1} \preceq t^{j,1}$, then $s \preceq t$.
  \end{enumerate}
\end{lemma}
\begin{proof}
  Part (1) follows from (K3) and \cref{lem:vartheta}(2) by a simple induction.

  We show part (2): that $s \preceq t$. If $s = t$ it is trivial, so assume
  otherwise. If $s$ and $t$ are both $\omega$-sums, it follows readily from
  (K3).

  Let $t$ be an $\varepsilon$-term with $t = \vartheta\eta =
  \vartheta(\Omega^{l-1} \cdot \alpha'_{l-1} + \dots + \Omega^0 \cdot
  \alpha'_0)$. Assume that $s$ is also an $\varepsilon$-term with $s =
  \vartheta\xi = \vartheta(\Omega^{k-1} \cdot \alpha_{k-1} + \dots + \Omega^0
  \cdot \alpha_0)$. For every $i < k$, the $j$ in the assumption satisfies $i
  \leq j$ (by $s^{i,0} \preceq t^{j,0}$), and so $i < l$ and $s^{i,1} \preceq
  t^{j,1} \preceq t^{i,1}$. Thus, $k \leq l$, and $\alpha_i \preceq s^{i,1}
  \preceq t^{i,1} \prec t$ (by part (1)), which gives us $\xi^* \prec t$.

  For (K1)(a), it remains to show that $\xi \prec \eta$. If $k < l$, it is
  obvious. If $k = l$, let $i$ be the largest number with $\alpha_i \neq
  \alpha'_i$. Then $s^{i,1} = \gamma \oplus \alpha_i$ and $t^{i,1} = \gamma
  \oplus \alpha'_i$ for the same $\gamma$, and since $s^{i,1} \preceq t^{i,1}$
  we get $\alpha_i \prec \alpha'_i$. Thus, $\xi \prec \eta$.

  Finally, assume that $s$ is an $\omega$-sum. Then $s^{0,0} \preceq t^{j,0}
  \prec t$ (by part (1)) for some $j < l$, and thus $s \prec t$ by (K3).
\end{proof}

As before, for a term $t \in \SVO$, we define a set $D(t)$ closed under
arguments, which we use to define the map $e_\vartheta$ from terms in $\SVO$ to
dependent sequences over $\Tr{\omega}(\Signs)$.

\begin{definition}\label[definition]{def:D-kt}
  For $t \in \SVO$, let $D(t)$ be the smallest set such that:
  \begin{enumerate}
  \item $0 \in D(t)$, $t \in D(t)$;
  \item if $s \in D(t)$ is non-zero with arguments $(s^{i,0}, s^{i,1})_{i<k}$
    then $s^{i,0}, s^{i,1} \in D(t)$ for all $i < k$.
  \end{enumerate}
  The arguments of an $\omega$-sum have smaller size, and those of an
  $\varepsilon$-term have fewer nested $\vartheta$ symbols. Thus, $D(t)$ is
  finite, and by \cref{lem:kt-arguments}(1), $t$ is its largest element.
\end{definition}

\begin{definition}\label[definition]{def:e-kt}
  Let $t \in \SVO$. Set $\delta_0 = \delta_1 = \delta_2 = 0$, and let $\delta_3 \prec
  \delta_4 \prec \dots \prec \delta_{n-1}$ be all the elements of $D(t)$ listed in
  increasing order, so that $\delta_3 = 0$ and $\delta_{n-1} = t$. We define the
  sequence $e_\vartheta(t) = \Seqq{x_0, x_1, \dots, x_{n-1}}$ as follows: if $\delta_i =
  0$ then $x_i = \leaf{+}$; otherwise
  $$
  x_i = \vertex{0}{\tau_0, \dots, \tau_{k-1}}, \qquad \tau_j =
  \vertex{r}{\ptr{a_j}{+}, \ptr{b_j}{-}} \text{ for } j < k,
  $$
  where $a_j, b_j \geq 3$ are the indices with $\delta_{a_j} = (\delta_i)^{j,0}$
  and $\delta_{b_j} = (\delta_i)^{j,1}$ (where $((\delta_i)^{j,0},
  (\delta_i)^{j,1})_{j < k}$ are the arguments of $\delta_i$), and $r = 1$ if
  $\delta_i$ is an $\omega$-sum and $r = 2$ if it is an $\varepsilon$-term (this
  is why we need the initial shift by 3).
\end{definition}

By \cref{lem:kt-arguments}(1), we have $a_j, b_j < i$, and obviously $r < a_j,
b_j$. Thus, $e_\vartheta(t)$ is again a dependent sequence, with leaf indices
$0$, $1$, $2$, and $3$. Note that, as for $e$, we use the signs to distinguish
the two arguments, and the ranks $1$ and $2$ to tell $\varepsilon$-terms apart
from $\omega$-sums.

\begin{example}
  Let $t = \vartheta(\Omega \cdot \omega + 1)$, where $1 = \omega^0$ and $\omega
  = \omega^1$. The pairs of arguments of $t$ are $(0, \omega+1)$ and $(1,
  \omega)$, and $D(t)$ consists of $0 \prec 1 \prec \omega \prec \omega+1 \prec
  t$. Thus, $e_\vartheta(t) = \Seqq{x_0, \dots, x_7}$ has $x_0 = x_1 = x_2 = x_3
  = \leaf{+}$ and:
  \begin{gather*}
    x_4 = \vertex{0}{\vertex{1}{\ptr{3}{+}, \ptr{3}{-}}}, \qquad
    x_5 = \vertex{0}{\vertex{1}{\ptr{4}{+}, \ptr{3}{-}}}, \qquad
    x_6 = \vertex{0}{\vertex{1}{\ptr{4}{+}, \ptr{4}{-}}}, \\
    x_7 = \vertex{0}{\vertex{2}{\ptr{3}{+}, \ptr{6}{-}},
      \vertex{2}{\ptr{4}{+}, \ptr{5}{-}}}.
  \end{gather*}
  Here, $x_4, \dots, x_7$ correspond to $1$, $\omega$, $\omega+1$, and $t$
  respectively. For instance, the children of $x_7$ have rank $2$ since $t$ is
  an $\varepsilon$-term, and the ranks $3$ and $6$ refer to the indices of $x_3$
  and $x_6$.
\end{example}

Now we see how $\leA{\nu}$ behaves on the elements of $e_\vartheta(t)$ that are
not leaf vertices. The analogous \cref{lem:elements} from before helps here.

\begin{lemma}\label[lemma]{lem:kt-elements}
  Let $\sigma = \vertex{0}{\sigma_0, \dots, \sigma_{k-1}}$ and $\tau =
  \vertex{0}{\tau_0, \dots, \tau_{l-1}}$ be trees in $\Tr{\omega}(\Signs)$,
  where $\sigma_i = \vertex{r}{\ptr{a_i}{+}, \ptr{b_i}{-}}$ for $i < k$ and
  $\tau_j = \vertex{r'}{\ptr{c_j}{+}, \ptr{d_j}{-}}$ for $j < l$. Let $\nu$ be
  a weakly increasing partial map defined on $\sigma$ such that $\nu(r) > 0$ and
  $\sigma \leA{\nu} \tau$. Then $\nu(r) \leq r'$, and for every $i < k$ there
  is some $j < l$ with $\nu(a_i) \leq c_j$ and $\nu(b_i) \leq d_j$.
\end{lemma}
\begin{proof}
  Let $i < k$. Since $\sigma_i \leT \sigma$, we get $\sigma_i \leA{\nu} \tau$ by
  \cref{lem:along}(2). Since $\tau$ has rank $0$ and $\nu(r) > 0$, $\sigma_i
  \leA{\nu} \tau$ can only hold by (T3b), that is, $\sigma_i \leA{\nu} \tau_j$
  for some $j < l$. The claim then follows from \cref{lem:elements}.
\end{proof}

Finally, we show the fact that $e_\vartheta$ is an order-reflecting map.

\begin{theorem}\label[theorem]{thm:e-kt}
  For all $s, t \in \SVO$, $e_\vartheta(s) \ws e_\vartheta(t)$ implies $s \preceq t$. Thus, $e_\vartheta$
  is an order-reflecting map from $\SVO$ ordered by $\preceq$ to dependent sequences
  over $\Tr{\omega}(\Signs)$ ordered by $\ws$.
\end{theorem}

\begin{proof}
  Let $x = e_\vartheta(s)$ and $y = e_\vartheta(t)$, and let $(\delta^s_i)_{i < |x|}$ and
  $(\delta^t_j)_{j<|y|}$ be the terms from \cref{def:e-kt} for $s$ and $t$
  respectively. Let $\nu$ witness $x \ws y$. First we show that $\delta^s_i
  \preceq \delta^t_{\nu(i)}$ for every $i < |x|$ by induction on $i$.

  When $i \leq 3$, $\delta^s_i = 0$ and the statement is trivial. Let $i > 3$.
  Then $x_i$ is an internal vertex, and since $x_i \leA{\nu} y_{\nu(i)}$, so is
  $y_{\nu(i)}$. Let $x_i = \vertex{0}{\sigma_0, \dots, \sigma_{k-1}}$ and
  $y_{\nu(i)} = \vertex{0}{\tau_0, \dots, \tau_{l-1}}$ with $\sigma_j =
  \vertex{r}{\ptr{a_j}{+}, \ptr{b_j}{-}}$ for $j < k$ and $\tau_{j'} =
  \vertex{r'}{\ptr{c_{j'}}{+}, \ptr{d_{j'}}{-}}$ for $j' < l$. We have $\nu(r) >
  0$ since $0$ is a leaf index of $y$, and can have at most one preimage. By
  \cref{lem:kt-elements}, we get $\nu(r) \leq r'$, and for every $j < k$ there
  is some $j' < l$ with $\nu(a_j) \leq c_{j'}$ and $\nu(b_j) \leq d_{j'}$.

  Since $a_j < i$, we can apply the induction hypothesis and get $\delta^s_{a_j}
  \preceq \delta^t_{\nu(a_j)}$, and $\delta^t_{\nu(a_j)} \preceq
  \delta^t_{c_{j'}}$ since $\nu(a_j) \leq c_{j'}$. Thus, $\delta^s_{a_j} \preceq
  \delta^t_{c_{j'}}$, and similarly $\delta^s_{b_j} \preceq \delta^t_{d_{j'}}$.

  If $\delta^s_i$ is an $\varepsilon$-term and $\delta^t_{\nu(i)}$ is an $\omega$-sum,
  then $r = 2$ and $r' = 1$, so $\nu(2) \leq 1$. This is not possible since $0$
  and $1$ are leaf indices of $y$, and each can have at most one preimage by
  definition. Thus, $\delta^s_i$ is an $\omega$-sum or
  $\delta^t_{\nu(i)}$ is an $\varepsilon$-term, and we get $\delta^s_i \preceq
  \delta^t_{\nu(i)}$ by \cref{lem:kt-arguments}(2).

  When $i = |x| - 1$, this gives us $s \preceq \delta^t_{\nu(i)} \preceq t$.
\end{proof}

\subsection{Results}
\label{sec:results-kruskal}

Again, we piece together the two parts. Let us restate the combined theorem for
convenience.

\THMkruskal*

\begin{proof}
  For (1), we use the maps $S$ from \cref{def:S}, and $e_\vartheta$ from
  \cref{def:e-kt}. By \cref{thm:trees} and \cref{thm:e-kt}, their composition $S
  \circ e_\vartheta$ is an order-reflecting map from $\SVO$ to $\ST_{\omega^2}$.
  Thus, if $\ST_{\omega^2}$ is well-quasi-ordered, then so is $\SVO$. By
  \cref{lem:vartheta}(1) it is a linear order, and thus a well-order.

  This argument can be carried out in $\RCA$, just as in the proof of
  \cref{thm:reduction}. The ordinal notation system $(\SVO, \prec)$ and its
  properties -- including linearity -- are also formalizable in $\RCA$; this is
  noted in \cite{RathjenWeiermann}.

  Over $\ACA$, $\mathrm{KT}(\omega)$ is equivalent to the well-ordering of
  $\SVO$ \cite[Corollary~2.1]{RathjenWeiermann}. Since $\FRA$ implies $\ACA$, we
  get part (2) using Montalbán's theorem \cite[Theorem~4.2]{MontalbanJullien}
  and part (1).

  Finally, since $(\Pi^1_2\text{-}\mathsf{BI})_0$ (which includes $\ACA$) cannot
  prove $\mathrm{KT}(\omega)$ \cite[Corollaries~2.1 and~9.3]{RathjenWeiermann},
  we get part (3).
\end{proof}

\section{Remarks}
\label{sec:remarks}

This proof is a distillation of a more general project to characterize signed
trees (of arbitrary ranks). Surprisingly, just $\omega^2$ ended up sufficing to
get iterated Veblenian lower bounds (the first conjecture was $\omega^\omega$ or
$\varepsilon_0$), and then the stronger system for $\vartheta\Omega^\omega$.
Restricting the more general characterization to just $\omega^2$ also led to the
present definition of dependent sequences. The obvious questions are, of course,
the precise strength of the well-quasi-ordering of $\ST_{\omega^2}$, and more
broadly, of $\FRA$ itself.

This preprint is a rough draft, and there might be occasional slips and hurried
proofs. The section on Kruskal's theorem was also added quite recently, so the
rest of the preprint (for now) does not emphasize it too much.

\subsection*{A note on fair use}

In this day and age, the temptation to throw preprints into a mechanical grinder
to get it to spit out lines and lines of ``mathematical'' text, without a care
for authorship or comprehensibility, is quite high: please resist that
temptation. That said, comments, suggestions, and -- especially -- ideas on how
to extend these results are quite welcome (though, as mentioned above, the full
characterization is also being slowly worked on).

\bibliographystyle{amsplain}
\bibliography{main}

\end{document}